\documentclass{amsart}

\usepackage{amssymb,amsmath}
\usepackage{url}
\usepackage{amscd}
\usepackage{texdraw}
\usepackage[all]{xy}
\usepackage{fancyhdr}
\usepackage{amsmath}

\usepackage{graphicx}
\usepackage{subcaption}

\usepackage{amscd,color}
\usepackage[shortlabels]{enumitem}

\theoremstyle{plain}
\newtheorem{thm}{Theorem}

\newtheorem{cor}[thm]{Corollary}
\newtheorem{prop}[thm]{Proposition}
\newtheorem{lemma}[thm]{Lemma}
\newtheorem{defn}{Definition}

\newtheorem{remark}{Remark}[section]

\input txdtools

\newcommand{\cali}{{\mathcal I}}

\newcommand{\calg}{{\mathcal G}}

\newcommand{\calm}{{\mathcal M}}

\newcommand{\calp}{{\mathcal P}}

\newcommand{\calz}{{\mathcal Z}}

\newcommand{\CC}{{\mathbb C}}

\newcommand{\RR}{{\mathbb R}}

\newcommand{\la}{\lambda}

\begin{document}

\title[Accessibility]{Accessible Bifurcation parameters for Transcendental Meromorphic Functions with Two Asymptotic Values}

\author{Tao Chen}
\address{Department of Mathematics, Engineering and Computer Science,
Laguardia Community College, CUNY, 31-10 Thomson Ave. Long Island
City, NY 11101, and, The Ph.D. Program in Mathematics, Graduate
Center of the City University of New York; New York, NY 10016}
\email{tchen@lagcc.cuny.edu}

\author{Yunping Jiang}
\address{Department of Mathematics, Queens College of the City University
of New York, Flushing, NY 11367-1597, and, The Ph.D. Program in
Mathematics, Graduate Center of the City University of New York;
New York, NY 10016}
\email{yunping.jiang@qc.cuny.edu}

\author{Linda Keen}
\address{The Ph.D. Program in Mathematics, Graduate Center of the City
University of New York; New York, NY 10016}
\email{linda.keenbrezin@gmail.com}

\thanks{This material is based upon work supported by the Simons Foundation (numbers 523341 and 942077),  AMS-Simons Research Enhancement Grant for Primarily Undergraduate Institution (PUI) Faculty 316786, and PSC-CUNY awards. }




\begin{abstract}
Transcendental meromorphic functions whose singular set consists of $2$ asymptotic values depend, up to affine conjugations, on two complex parameters.  The parameter space consists of hyperbolic components in which the dynamics are stable, and their complement, the bifurcation locus. For the exponential family or the uni-pole family, the bifurcation locus contains buried points and boundary points. For the exponential family or the uni-pole family, the bifurcation locus contains many buried points in a slice. We prove that these buried points are actually boundary points in the two-dimensional space. Therefore, hyperbolic maps can access them. 
\end{abstract}
%
%
%

\maketitle

\begin{center}
{\large Dedicated to the memory of Bob Devaney whose work on transcendental dynamics has been an inspiration to all of us. 
}
\end{center}

\section{introduction} 

We consider the space of all transcendental meromorphic functions whose singular set consists of $2$ asymptotic values. Up to affine conjugations, the first space we consider is 
$$ 
\mathcal{M}_2 = \{ g_{k,t}(z)=k+\frac{e^z}{1+te^z}\; ;\; k,  t\in \mathbb{C}\}.
$$
The set of asymptotic values of $g_{k,t}$ is $\{ k, k+1/t\}$. We call $(k,t)$ a hyperbolic parameter if both asymptotic values of $g_{k,t}$ are attracted to attracting periodic cycles of $g_{k,t}$. Let ${\mathcal H}$ be the set of all hyperbolic parameters $(k,t)$. It is an open set and thus is a union of countably many connected open domains $U_{m}$, called hyperbolic components.
The hyperbolicity conjecture is that it is also a dense set.  

\begin{figure}[ht]

    \begin{center}
\includegraphics[width=8in]{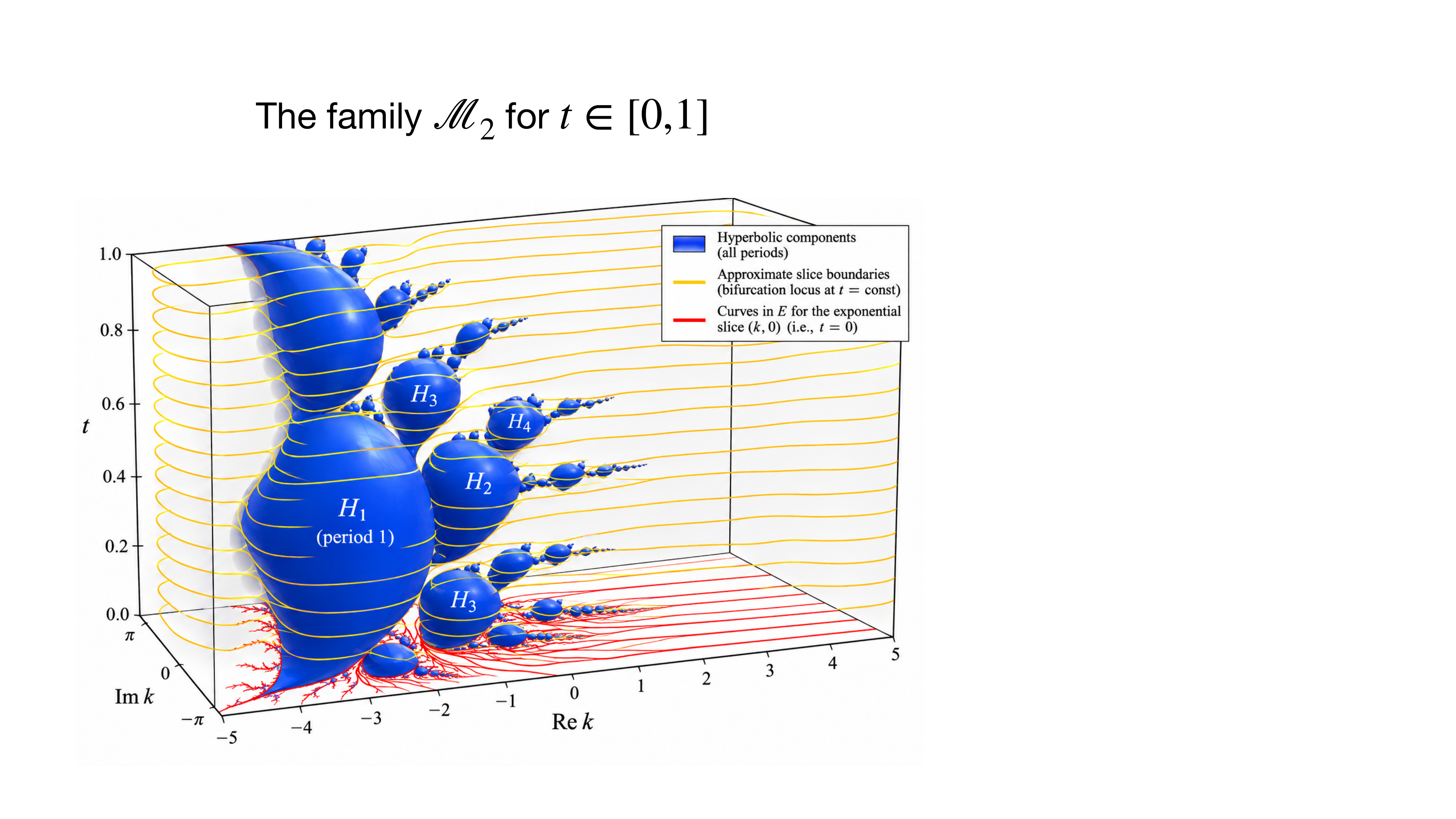}
\end{center}
\caption{}
  \label{M2}
\end{figure}

The bifurcation locus $\mathcal{BL}$ is in the complement ${\mathbb C}^{2}\setminus {\mathcal H}$. If the hyperbolicity conjecture holds, then $\mathcal{BL} ={\mathbb C}^{2}\setminus {\mathcal H}$, and it contains only two types of points. One type of point is called a boundary point; that is, it is a boundary point of some hyperbolic component. The other is called a buried point; that is, it is not a boundary point for any hyperbolic component.   
 Figure~\ref{M2} shows the 3 real dimensional subspace of $\calm_2$ for $k \in \CC$ and $t\in [0,1]$.  The hyperbolic components are blue, and points in $\mathcal{BL}$ are red.

For any fixed $t$ such that $k+1/t$ is attracted to a periodic cycle under $g_{k,t}$, there is a one-dimensional slice 
$$
{\mathcal S}_{t} = \{ g_{k}(z)=g_{k,t}(z)=k+\frac{e^z}{1+te^z}\; ;\; k \in \mathbb{C}\}.
$$
For any fixed $k$ such that $k$ is attracted to a periodic cycle under $g_{k,t}$, there is  a one-dimensional slice 
$$
{\mathcal S}_{k} = \{ g_{t}(z)=g_{k,t}(z)=k+\frac{e^z}{1+te^z}\; ;\; t \in \mathbb{C}\}.
$$
In each of these slices there are the sets ${\mathcal H}_{t}$ of hyperbolic parameters and the bifurcation locus $\mathcal{BL}_{t}$ (respectively, ${\mathcal H}_{k}$ and $\mathcal{BL}_{k}$). 
The set ${\mathcal H}_{t}$ (respectively,  ${\mathcal H}_{k}$) is open and a union of countably many hyperbolic components $U_{m,t}$ (respectively, $U_{m,k}$). 
A point $k\in \mathcal{BL}_{t}$ (respectively,  $t\in \mathcal{BL}_{k}$) is called a boundary point if $k\in \partial  U_{m,t}$ (respectively,  $t\in \partial U_{m,k}$). 
A point $k\in \mathcal{BL}_{t}$ (respectively,  $t\in \mathcal{BL}_{k}$)  is called a buried point if $k=\lim_{n\to \infty} k_{n}$ for $k_{n}\in U_{m_{n}, t}$ and $U_{m_{n}, t}$ are different hyperbolic components (respectively, $t=\lim_{n\to \infty} t_{n}$ for $t_{n}\in U_{m_{n}, k}$ and $U_{m_{n}, k}$ are different hyperbolic components).  


A special slice called the exponential family
$$
{\mathcal S}_{t=0} = \{ f_{k}(z)=k+e^z\; ;\; k \in \mathbb{C}\}
$$
was studied extensively in~\cite{D,Y,ZL}). It was shown that the set of {\em escaping parameters}
$$
\mathcal{E}=\{k\in \mathcal{S}_{t=0}\;;\;\ f^n_k(k)\to \infty\}
$$
lies in the bifurcation locus $\mathcal{BL}_{t=0}$.
In~\cite{FRS}, it was shown that $\mathcal{E}$ consists of uncountably many unbounded disjoint curves. Some endpoints of these curves lie in $\mathcal{E}$, while others do not. For example, the interval $(-1, \infty)\subset \mathcal{E}$, while its endpoint $-1\notin \mathcal{E}$.  Denote the interior points of these curves by $\mathcal{I}$. In~\cite {BBS}, it was shown that the Hausdorff dimension of $\mathcal{I}$ is $1$, while that of $\mathcal{E}$ is $2$. All of the points in $\mathcal{I}$ are buried points in the bifurcation locus $\mathcal{BL}_{t=0}$ (refer to~\cite{D,Y,ZL}). 

\begin{figure}[ht]
  \centering
  \begin{subfigure}[b]{0.5\linewidth}
    \centering\includegraphics[width=7.6cm]{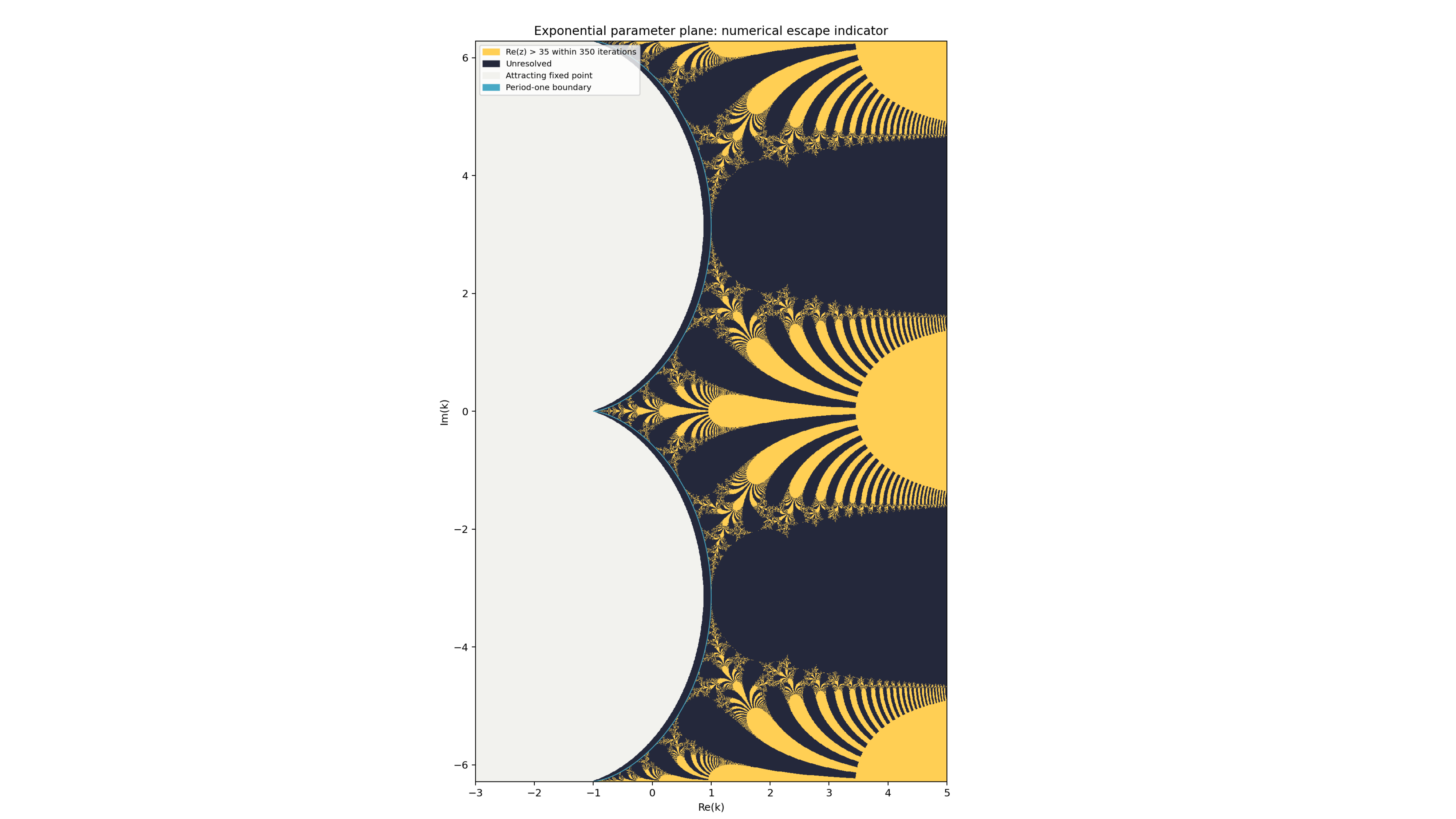}

  \end{subfigure}%
  \begin{subfigure}[b]{0.5\linewidth}
    \centering\includegraphics[width=7.6cm]{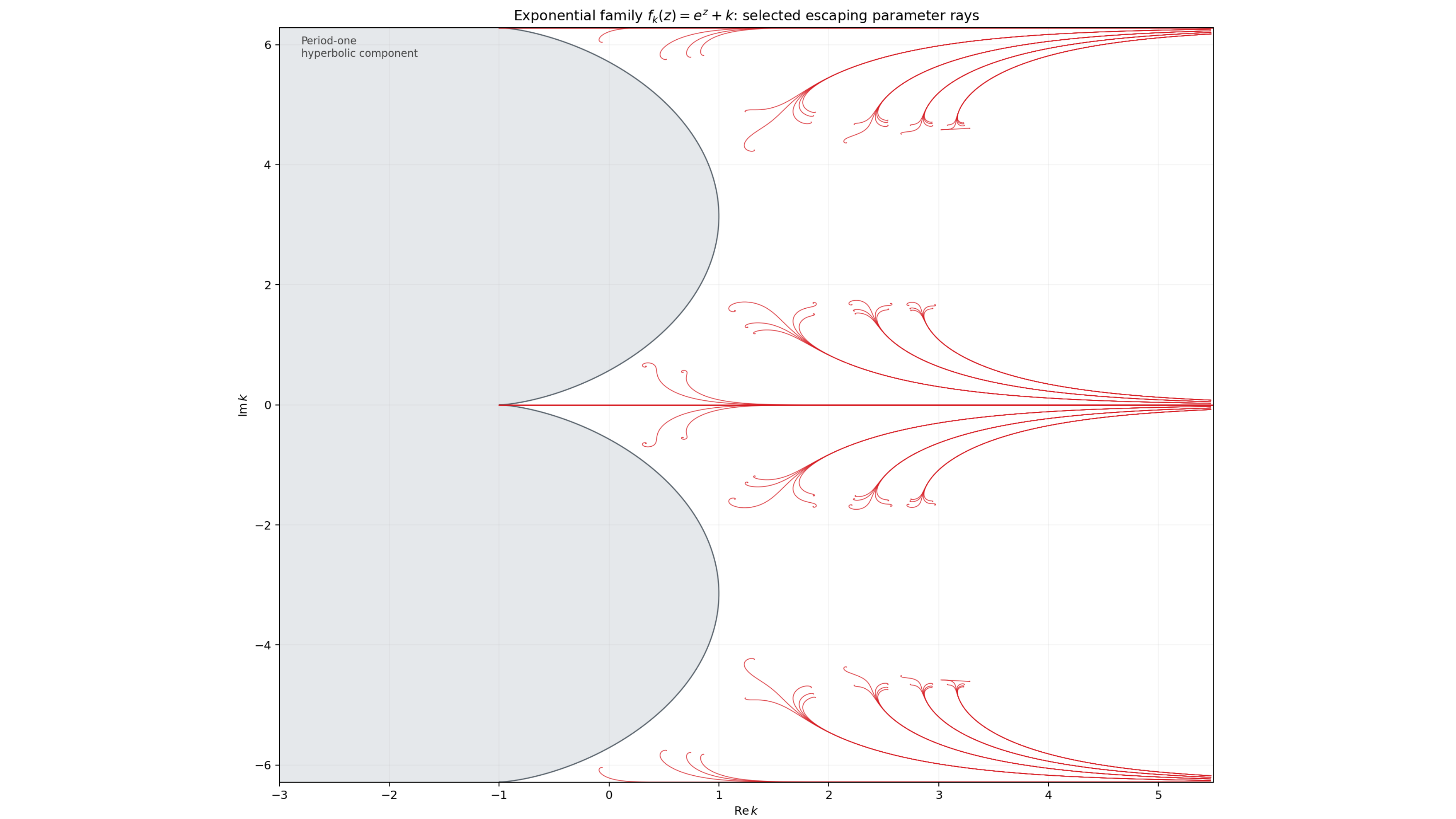}
    \end{subfigure}

  \caption{}
  \label{expfam}
\end{figure}

Figure~\ref{expfam}  illustrates the parameter space   $\mathcal{S}_{t=0}$ and the escaping locus $\mathcal{E}$ respectively. 

The main result of this paper is that these points are actually boundary points of the bifurcation locus $\mathcal{BL}$ and thus, can be accessed by hyperbolic maps. More precisely,  

\begin{thm}\label{main}   
   For each interior point $k$ on a curve in $\mathcal{I}$, there exists an $\epsilon>0$ such that for any $t\in (0,\epsilon)$, $g_{k,t}(z)$ has an attracting fixed point, attracting both asymptotic values $k$ and $k+1/t$. So for the slice, 
   $$
   \mathcal{S}_{k} = \{ g_{t}(z)=k+\frac{e^z}{1+te^z}, t\in \mathbb{C}\},
   $$ 
    $0$ is a boundary point in $\mathcal{BL}_{k}$; that is, $(k,0)$ is a boundary point of $\mathcal{BL}$.
\end{thm}

%

\begin{figure}[ht]
     \centering
\centerline{\includegraphics[width=7.5in.]{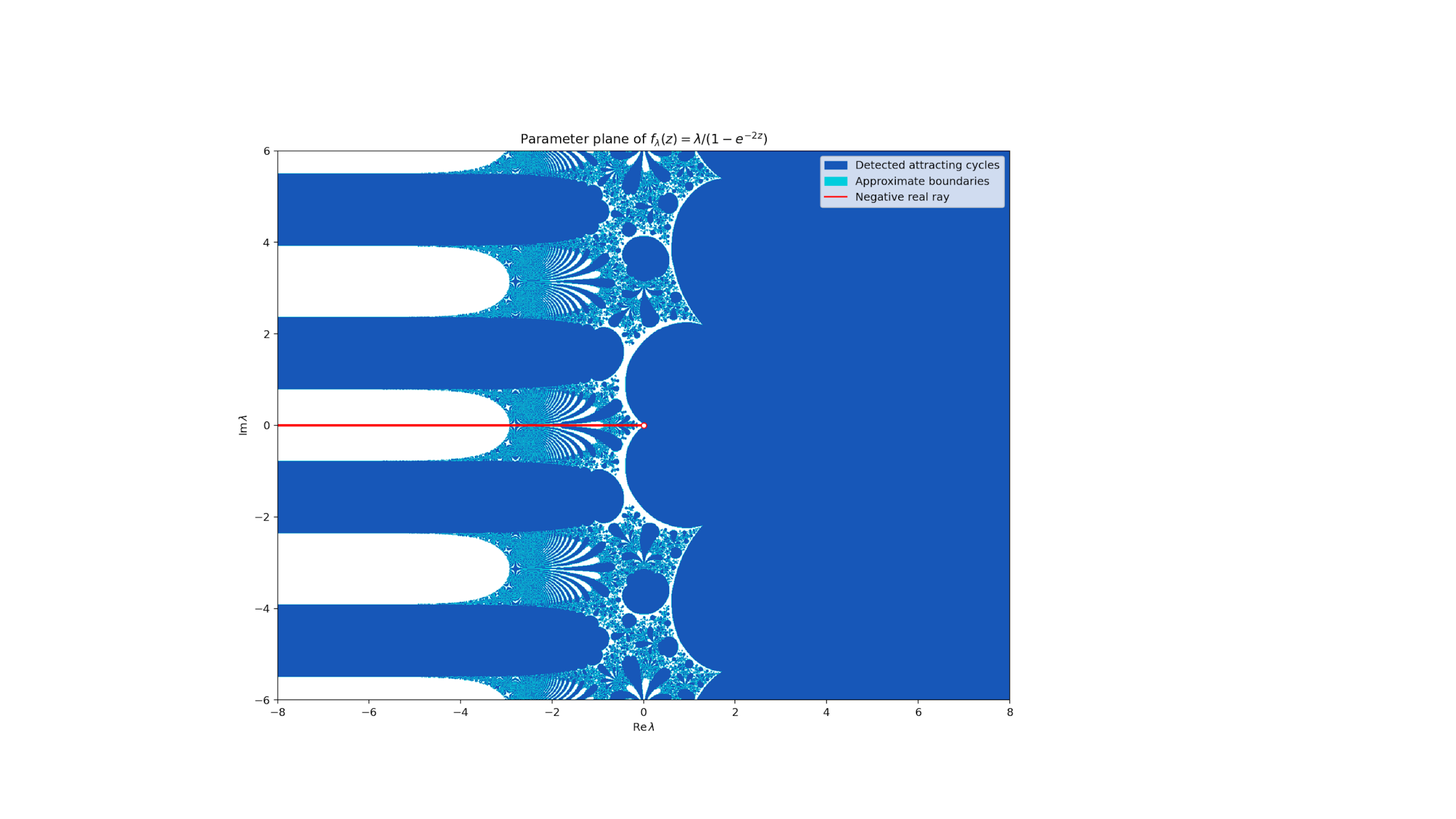}}
\caption{}
  \label{zeropole}
\end{figure}

The second space we consider is 
$$
\mathcal{F}_{\lambda, t}= \{ f_{\lambda,t}(z)=\frac{\lambda-te^{-2z}}{1-e^{-2z}}, \lambda\in \mathbb{C}^{*}, t\in \mathbb{C} \}.
$$
A slice called the uni-pole family 
$$
 \mathcal{Z}=\{f_\lambda(z)=\frac{\lambda}{1-e^{-2z}}\;;\;\lambda\in \mathbb{C}^*\}. 
 $$ 
was studied in \cite{CK2}. Each function in the family has asymptotic values $0$ and $ \lambda$. Since $f_\lambda(0)=\infty$, it is called a uni-pole map. 
The parameter space of the uni-pole maps in shown in Figure~\ref{zeropole}.

It was shown in~\cite{CK2},  that for every $\lambda<0$, $f_{\lambda}$ is not hyperbolic;  in fact, $\omega_{f_\lambda}(\lambda)=\{0,\infty\}$.  Thus the negative real line $\RR^-=(-\infty, 0)$ is in the bifurcation locus of this family.  The points on the negative real line, however, are not on the boundary of a hyperbolic component for $\mathcal{Z}$. Actually, they are buried points; that is, for every $\lambda\in \RR^-$, there exists a sequence of $\lambda_n\in \mathbb{C}^*$, such that $\lambda_n\to \lambda$, and $f_{\lambda_n}$ has an attracting cycle of period $2n+1$. 

\begin{figure}[ht]
     \centering
\centerline{\includegraphics[width=8in.]{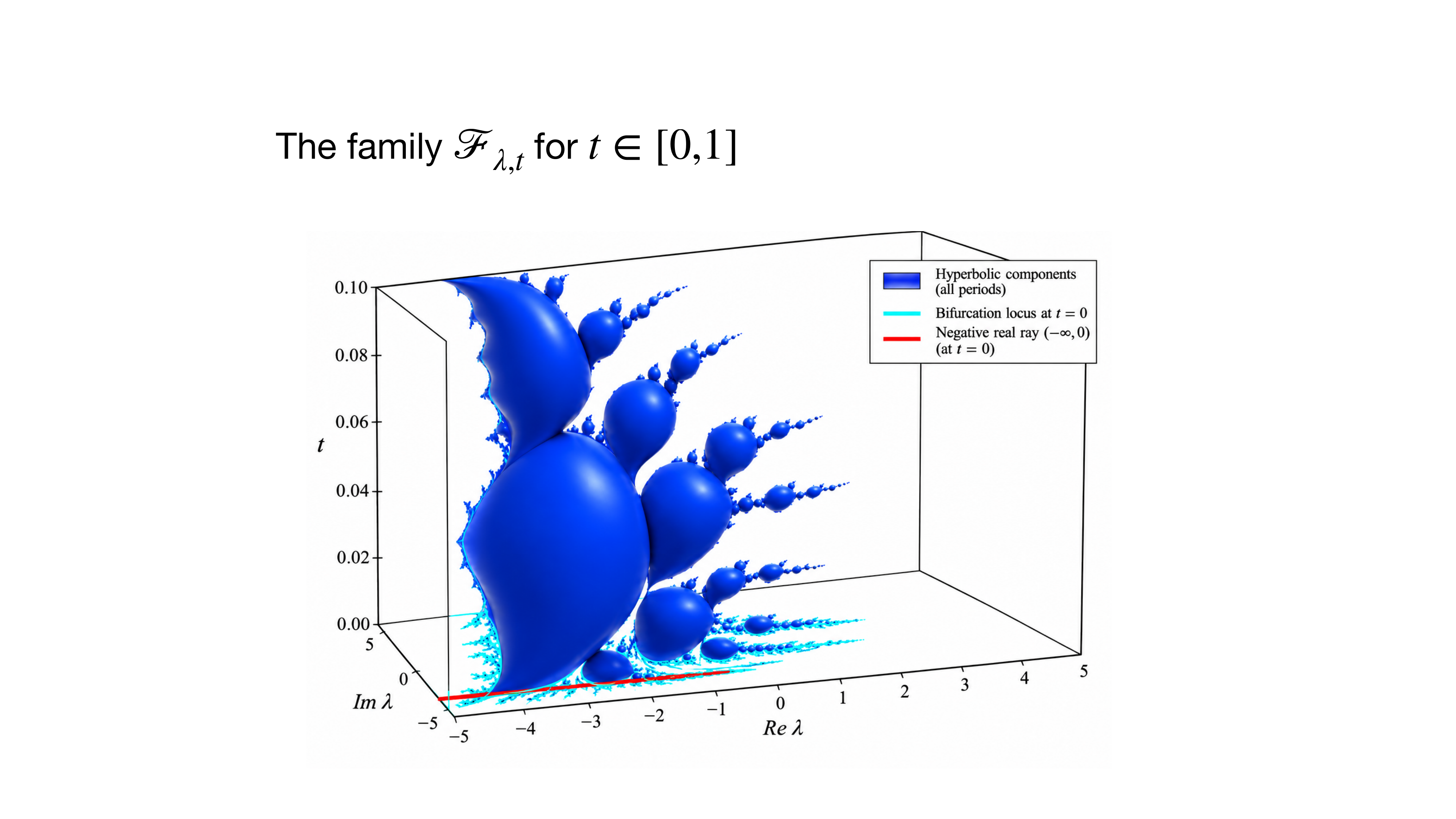}}
\caption{}
  \label{unipole}
\end{figure}

Our second main result shows that each point on the negative real line is actually a boundary in the family $\mathcal{F}_{\la,t}$;  thus it can be accessed by hyperbolic maps.   This family is shown in Figure~\ref{unipole}.

\medskip
\begin{thm}~\label{2nd} 
For every $\lambda<0$, there exists a $t_0>0$, such that for each $t\in (0, t_0)$, the map $f_{\lambda,t}(z)$ has an attracting cycle of period $2$, which attracts both real asymptotic values $t$ and $\lambda$. 
\end{thm}

\section{The proof of Theorem~\ref{main}.}  The proof is divided into three parts: 
\begin{enumerate}
  \item We find a half plane $H_k$ such that 
  $$
  \overline{g_{k,t}(H_k)}\Subset H_k.
  $$
  Then the Denjoy-Wolff Theorem implies that $ H_k$ has an attracting fixed point of $g_{k,t}$, and every point in $H_k$ is attracted to it. 
  \item We show that the asymptotic value $k+1/t\in H_k$ and is thus attracted to the attracting fixed point.   
  \item  We show the orbit of the asymptotic value $k$ eventually enters $H_k$ and so is also attracted to the attracting fixed point.   
\end{enumerate}

\medskip
The proof follow from several lemmas. For any $k\in \mathbb{C}$, let 
$$
H_k=\{z:\ \ \Re z>\frac{1}{t}+\Re k-1\}.
$$

\medskip
\begin{lemma} For sufficiently small  $t>0$, 
$$
\overline{g_{k,t}(H_k)}\subset H_k,
$$ 
so there is an attracting fixed point of $g_{k,t}$ in $H_k$.  
\end{lemma}  

\begin{proof}  For any $z\in H_k$, 
\begin{equation}\label{Radius} 
|g_{k,t}(z)-k-\frac{1}{t}|=|\frac{1}{t(1+te^z)}|<\frac{1}{t^2e^{\frac{1}{t}+\Re k-1}-1}\to 0 \text{ as } t\to 0^+
\end{equation}
Therefore 
$$
\overline{g_{k,t}(H_k)}\subset H_k.
$$
The Denjoy-Wolff theorem  guarantees that $g_{k,t}$ has an attracting fixed point $p_{k}$ in $H_k$, and all other points $q\in H_{k}$ are attracted to $p_{k}$; that is,
$$
\lim_{n\to \infty} g^{n}_{k, t} (q)=p_{k}.
$$

\end{proof}

By the definition of $H_k$,   $k+1/t\in H_k$. Therefore  
 \begin{lemma}
The asymptotic value $k+1/t$ is attracted to the fixed point $p_{k}$. 
\end{lemma} 
 
For any $k\in \mathcal{I}$, set $w_n=g^n_{k,t}(k)$ and set $z_n=f_k^n(k). $
 
\begin{lemma} For all sufficiently small $t$,   $w_n$ eventually enters $H_k$. That is, the asymptotic value $k$ is attracted to the fixed point $p_{k}$. 

\end{lemma}
 \begin{proof}

  
Since $k\in \mathcal{I}$ is an interior point of an escaping parameter ray,  
$$
\lim_{n\to \infty} f_k^n(k)=\infty,
$$
hence 
$$
\lim_{n\to \infty} \Re z_n = +\infty.
$$
Moreover, there must be integers $s_n$ such that $|\Im z_n|$ stays relatively close to $2\pi s_n$ (otherwise it would be mapped to the left half-plane). The real part $\Re z_n$ grows exponentially.  

Using the notation introduced in \cite{FRS} to model exponential growth, we set 
$F(x)=e^x-1$.  Then, as is shown there,  
there is a $T=T(k)>0$, and integers $s_n$ such that
\begin{equation}\label{orbf}z_n = F^n(T)+2\pi i s_{n}+o(1)
\end{equation}
Set $ X_n=F^n(T). $ Then $ \Re z_n=X_n+o(1) $ and,
\begin{equation}\label{orbit}
e^{z_n} = e^{X_n}(1+o(1)) = \bigl(X_{n+1}+1\bigr)(1+o(1)).
\end{equation} Thus $e^{z_n}$ is asymptotically a large positive real number.

Let 
$$ 
L=\log\frac{1}{t} 
$$ 
and let $N=N(t)$ be the first integer such that 
$$ 
X_{N-1}< L\leq X_N.
$$ 
Since $X_{N-1}=e^{X_{N-2}}-1,$ 
$$ 
e^{X_{N-2}}=X_{N-1}+1<L+1. 
$$ 
Therefore
\begin{equation}\label{factor}
  t e^{X_{N-2}} < t(L+1)=t(\log(1/t)+1) \longrightarrow 0 \text{ as } t\to 0^+.
\end{equation} 
Set $\delta_n=w_n-z_n.$ We use induction to show 
\begin{equation}\label{distortion} 
\lim_{t\to 0^+}\max_{0\leq j\leq N-1} |\delta_j|=0.
\end{equation}

Note that $\delta_0=0$. Assume that $|\delta_{j}|<1$. Then $$\delta_{j+1}=w_{j+1}-z_{j+1},$$ 
so that 
$$ \begin{aligned} \delta_{j+1} &=g_{k,t}(w_j)-f_k(z_j)\\ &= \left(e^{w_j}-e^{z_j}\right) + \left( \frac{e^{w_j}}{1+t e^{w_j}}-e^{w_j} \right)\\ &=\left(e^{w_j}-e^{z_j}\right)-\frac{te^{2w_j}}{1+te^{w_j}}. \end{aligned} $$

By the induction assumption  $ |\delta_j|\le 1,$ which implies $ \Re w_j\le \Re z_j+1. $ Since $ \Re z_j=X_j+o(1)$ there exists a constant $C_1$  such that 
$$ e^{\Re z_j}\le C_1 e^{X_j}. $$
Note that $$ e^{w_j}-e^{z_j} = e^{z_j}(e^{\delta_j}-1). $$ Since $|\delta_j|\le 1$, there is another constant $C_2$ such that $ |e^{\delta_j}-1|\le C_2|\delta_j|$, Thus
$$ |e^{w_j}-e^{z_j}| \le C_1C_2 e^{X_j}|\delta_j|. $$

For $j\le N-2$,   (\ref{factor}) implies that as $t \to 0^+$,
$$ t e^{X_j} \le t e^{X_{N-2}} \le t(L+1)\longrightarrow 0.$$
Thus, for sufficiently small $t$, $ |t e^{w_j}|\le 1/2. $ Consequently, 
$$ \left| \frac{t e^{2w_j}}{1+t e^{w_j}} \right| \le 2e^2C_1^2 t e^{2X_j}. $$  Set $C=\max\{C_1, C_2, 2e^2C_1^2\}$. 
Putting these together,  we obtain the recursive estimate
\begin{equation}\label{recursive}
  |\delta_{j+1}| \le C e^{X_j}|\delta_j| + C t e^{2X_j}, \qquad j\le N-2
\end{equation} 
Thus, by induction,   for each $1\leq j\leq N-1$,
\begin{equation}\label{perturbation}
  |\delta_j| \le C t \sum_{i=0}^{j-1} e^{2X_i} \bigl(\prod_{\ell=i+1}^{j-1} C e^{X_\ell}\bigr). 
\end{equation}

For each $i$, the corresponding summand is

$$ A_{i,j} := Ct\,e^{2X_i} \prod_{\ell=i+1}^{j-1}Ce^{X_\ell}. $$
Because $ L=\log(1/t),$  $ Ct=C e^{-L}. $  Moreover, 
$$ \prod_{\ell=i+1}^{j-1}Ce^{X_\ell} = C^{\,j-1-i} \exp\left(\sum_{\ell=i+1}^{j-1}X_\ell\right). $$
Therefore
$$ \begin{aligned} A_{i,j} &= C e^{-L}e^{2X_i} C^{j-1-i} \exp\left(\sum_{\ell=i+1}^{j-1}X_\ell\right)\\ &= C^{j-i} \exp\left( -L+2X_i+ \sum_{\ell=i+1}^{j-1}X_\ell \right). \end{aligned} $$
Because $ C^{j-i} = \exp\bigl((j-i)\log C\bigr),$ 
 $$ A_{i,j} = \exp\left( -L +2X_i +\sum_{\ell=i+1}^{j-1}X_\ell +(j-i)\log C \right).$$
Since  $ j\le N-1, $  $ j-i\le N$ so that  $ (j-i)\log C\le N\log C. $ Since $C$ is fixed and independent of $t,N,i$ and $j$,   $ N\log C=O(N). $
Therefore
$$ A_{i,j} \le \exp\left( -L +2X_i +\sum_{\ell=i+1}^{j-1}X_\ell +O(N) \right).  $$

Because $X_i\leq X_{N-2}\leq \log(L+1), i=0, \cdots, N-2$,  
 $$2X_i +\sum_{\ell=i+1}^{j-1}X_\ell\leq N\log (L+1).$$  
 Choose a fixed integer $n_0$ such that $X_{n_0}\geq 1$. Since for any $x\geq 1$, \\ $e^x-1-x\geq e-2$,  it follows that 
  $$X_{N-2}-X_{n_0}=\sum_{n_0}^{N-3}X_{i+1}-X_i\geq \sum_{n_0}^{N-3}e^{X_i}-1-X_i\geq (N-2-n_0)(e-2),$$ 
 and thus $N=O(\log L)$. Thus 
$$2X_i +\sum_{\ell=i+1}^{j-1}X_\ell +O(N) =O(\log(L))+O((\log L))^2)=o(L),$$ so that 
$$|\delta_{j+1}|\leq Ne^{-L+o(L)} =e^{-L+o(L)}\to 0 \text{ as } t\to 0^+.$$ 
Therefore, $$\lim_{t\to 0^+}\max_{1\leq j\leq N-1}|\delta_j|= 0. $$

Recall that $ \Re z_n=X_n+o(1), $ and $ z_{n+1}=e^{z_n}+k, $ so that 
$$ \Re(e^{z_n}) = \Re z_{n+1}-\Re k = X_{n+1}+O(1). $$
On the other hand,
$$ 
|e^{z_n}| = e^{\Re z_n} = e^{X_n+o(1)} = (X_{n+1}+1)(1+o(1)). 
$$
Together these say 
$$ \frac{e^{z_n}}{X_{n+1}+1}\longrightarrow 1.  $$
Because $ w_{N-1}-z_{N-1}\to 0,$  
$$
e^{w_{N-1}}=e^{z_{N-1}}(1+o(1))=(X_N+1)(1+o(1)).
$$

Now set $A=X_N+1$. Since $ X_{N-1}<L, $  $ A=e^{X_{N-1}}<e^L=1/t$ which implies  $0<tA<1$.
Recall that
$$ w_N = k+ \frac{e^{w_{N-1}}}{1+t e^{w_{N-1}}}.  $$
Since $$ \frac{e^{w_{N-1}}}{1+t e^{w_{N-1}}} = \frac{A}{1+tA}(1+o(1)), $$   for sufficiently small $t$,
$$
\Re w_N\geq \Re k+\frac{A}{3}.
$$
We now divide the  discussion  into  two cases:
\begin{itemize}
\item[Case 1:] Suppose $A\ge 9L$:
Then 
$$ 
\Re w_N \ge \Re k+3L. 
$$
Since $L\to\infty$, for any fixed \(C>0\) satisfying \(2e^{-C}<1\),  $\Re w_N>2L+C$ for sufficiently small $t>0$.
Furthermore,
$$ 
g_{k,t}(w_N)-\left(k+\frac{1}{t}\right) = -\frac{1}{t(1+t e^{w_N})}.
$$

Since $\Re w_N>2L+C$,  $ |t e^{ w_N}+1|>te^{\Re w_N}/2, $ it follows that 
$$ 
\left| g_{k,t}(w_N)-\left(k+\frac{1}{t}\right) \right| \le \frac{2}{t^2e^{\Re w_N}} < 2e^{-C}. 
$$
Thus 
$$ 
w_{N+1}\in D\left(k+\frac{1}{t},1\right) \subset H_k. 
$$
\item[Case 2:] Suppose $A<9L$:
Then  
$$ 
w_N-z_N = (e^{w_{N-1}}-e^{z_{N-1}}) - \frac{t e^{2w_{N-1}}} {1+t e^{w_{N-1}}}. 
$$
For the first term,  
$$
\begin{aligned} |e^{w_{N-1}}-e^{z_{N-1}}| &=e^{\Re z_{N-1}}|e^{\delta_{N-1}}-1|\\
&\le C e^{X_{N-1}+o(1)}|\delta_{N-1}|
&\leq CA|\delta_{N-1}|. 
\end{aligned}
$$ 
As $|\delta_{N-1}|\leq e^{-L+o(L)},$ and $A=O(L)$, it follows that 
$CA|\delta_{N-1}|\to 0$. 

For the second term, because  
$$
|e^{w_{N-1}}|\leq CA,
$$
and 
$$
|te^{w_{N-1}}|\leq tCA\leq 9CtL\to 0,
$$
$$
|\frac{te^{2w_{N-1}}}{1+te^{w_{N-1}}}|\leq CtA^2=O(tL^2)\to 0.
$$ 
Therefore 
$$
\delta_{N}\to 0.
$$
Hence 
$$ 
e^{w_N} = (X_{N+1}+1)(1+o(1)). 
$$

Let $ B=X_{N+1}+1=e^{X_N}. $ Since $ X_N\ge L, $ 
$$ 
B\ge e^L=\frac{1}{t}. 
$$ 
Thus $tB\ge 1$. 

Set $r=tB$. 
Note that
$$ 
w_{N+1} = k+\frac{e^{w_N}}{1+t e^{w_N}}=k+\frac{1}{t} \frac{r(1+o(1))} {1+r(1+o(1))}. 
$$
For sufficiently small $t>0$, the real part of the last fraction is uniformly bounded below by $1/3$ for all $r\ge 1$. 
Therefore
$$
\Re w_{N+1}\geq \Re k+\frac{1}{3t}.
$$
Since $ 1/t\gg L, $ for sufficiently small $t$,  
$\Re w_{N+1}>2L+C.$   
Finally, arguing as we did in Case (1),  we obtain 
$$ 
w_{N+2} \in D(k+\frac{1}{t},1)\subset H_k.
$$
\end{itemize}
\end{proof} 

\begin{cor}
  Each map $f_k(z)=e^z+k$, $k\in \mathcal{I}$, is accessible by hyperbolic maps in $\mathcal{H}$. 
\end{cor}

\section{Proof of Theorem~\ref{2nd}}


Like the proof of Theorem~\ref{main}, this proof is divided into three parts: 
\begin{enumerate}
  \item We  find a half plane $H$ such that 
  $$
  f^2_{\lambda,t}(H)\Subset H.
  $$
  Then, by the Denjoy-Wolff Theorem, there is an attracting cycle of period $2$ in $H$, and every point in $H$ is attracted to this cycle. 
  \item There exists a disk $D$, such that $t\in D$ and $f_{\lambda, t}(D)\subset H$ which implies that the asymptotic value $t$ is attracted to this attracting cycle of period $2$.   
  \item  The asymptotic value $\lambda$ is attracted to the cycle because the orbit of $\lambda$ eventually lands in $H$.  
\end{enumerate}

Let 
$$
H=\{z\in \mathbb{C}\;;\; \ \Re z\leq \frac{\lambda}{4t}\}.
$$

\medskip
\begin{lemma} If $t$ is sufficiently close to $0$, 
$$
\overline{f_{\lambda,t}^2(H)}\subset H.
$$
\end{lemma}

\begin{proof} 
Since 
$$ 
f_{\lambda, t}(z)-t = \frac{\lambda-t}{1-e^{-2z}} = \frac{(t-\lambda)e^{2z}}{1-e^{2z}}, 
$$
if $z \in H$, then  $$ |e^{2z}|=e^{2\Re z} \leq e^{\lambda/(2t)}\to 0 \text{ as }t\to 0^+,$$ and 
$$
|f_{\lambda, t}(z)-t|\leq 2(t-\lambda)e^\frac{\lambda}{2t}:=r_t.
$$
Therefore if  $D(t, r_t) = \{ z : |z-t|< r(t)\}$, 
$$
f_{\lambda,t}(H)\subset D(t, r_t).
$$
Since $t$ is small and positive, 
\begin{equation}~\label{dis}
D(t, r_t) \cap H=\emptyset.
\end{equation}`

To estimate the image of $D(t,r_t)$, note first that  
$$
f_{\lambda,t}(t)=\frac{\lambda-te^{-2t}}{1-e^{-2t}}=\frac{\lambda+O(t)}{2t+O(t^2)}=\frac{\lambda}{2t}+O(1).
$$ 
That is, 
$$
f_{\lambda,t}(t)-\frac{\lambda}{4t}=\frac{\lambda}{4t}+O(1),
$$ 
which implies that $f_{\lambda,t}(t)\in H$. 

Since $r(t)=o(t)$,  for any $z\in D(t,r_t)$, 
$$
\frac{t}{2}\leq |z|\leq \frac{3t}{2}.
$$  
Moreover,  
$$
|f_{\lambda, t}'(z)|=|\frac{2(t-\lambda)e^{-2z}}{(1-e^{-2z})^2}|\leq \frac{C}{t^2}.
$$ 
Thus  
$$
|f_{\lambda, t}(z)-f_{\lambda, t}(t)|\leq \frac{C}{t^2}|z-t|\leq \frac{2C(t-\lambda)e^{\frac{\lambda}{2t}}}{t^2}\to 0.
$$
Therefore 
$$
\overline{f^2_{\lambda, t}(H)}\subset H.
$$
Again the  Denjoy-Wolff theorem  guarantees that $f_{\la,t}^{2}$ has an attracting fixed point $p$ in $H$. Therefore, because of (\ref{dis}), $f_{\la,t}$ has an attracting cycle, 
$$
\mathcal{C}=\{ p_{0}=p, p_{1}=f_{\la, t} (p)\},
$$
of period $2$ in $H$. 
\end{proof}

As a corollary, since  $t\in D(t, r_t)$, we have 

\medskip
\begin{cor}
  The asymptotic value $t$ is attracted to the cycle $\mathcal{C}$.
\end{cor}

\medskip
\begin{lemma}
For sufficiently small $t>0$,
  the asymptotic value $\lambda$ eventually lands in $H$. 
\end{lemma}

  \begin{proof}
If   $t>0$ is sufficiently small,   $\lambda/(4t)<\lambda<0$. We will prove that
\begin{equation}\label{decreasing}
  f^2_{\lambda,t}(x)<x \text{ for } x\in [\frac{\lambda}{4t}, \lambda].
\end{equation}
For any $x<0$, let $y=f_{\lambda,t}(x)$. Then $$y=f_{\lambda,t}(x)=t+\frac{t-\lambda}{e^{-2x}-1}>t>0.$$ 
Since $y>0$,  $0<1-e^{-2y}<2y$.
Therefore, 
$$
f^2_{\lambda, t}(x)=f_{\lambda,t}(y)=t-\frac{t-\lambda}{1-e^{-2y}}<t-\frac{t-\lambda}{2y}.
$$
Thus, in order to obtain $f_{\lambda,t}^2(x)<x$, it is enough to show that 
$$ 
t-\frac{t-\lambda}{2y}<x, 
$$
or equivalently, that  
$$
y<\frac{t-\lambda}{2(t-x)}.
$$ 
Therefore, we need to show that 
\begin{equation}\label{middleStep}
  M(x)=\frac{t-\lambda}{2(t-x)}-t-\frac{t-\lambda}{e^{-2x}-1}>0 \text{ for } x\in [\frac{\lambda}{4t}, \lambda]. 
\end{equation}
Note that 
$$M'(x)=\frac{t-\lambda}{2(t-x)^2}-\frac{2(t-\lambda)e^{-2x}}{(e^{-2x}-1)^2}=\frac{t-\lambda}{2}(\frac{1}{(x-t)^2}-\frac{1}{\sinh^2(x)}).$$
If $t>0$, there is a unique negative solution $x(t)$ to $\sinh(x)=x-t$.   Therefore $M(x)$ is increasing in $(-\infty, x(t))$ and decreasing in $(x(t), 0)$, so the minimum of $M(x)$ is attained at an endpoint of the interval $[\lambda/(4t), \lambda]$. 

If $x=\lambda$, $$M(\lambda)=\frac{1}{2}-t-\frac{t-\lambda}{e^{-2\lambda}-1}\to \frac{1}{2}-\frac{-\lambda}{e^{-2\lambda}-1}, \text{ as }t\to 0^+. $$
For $\lambda<0$, $e^{-2\lambda}-1>-2\lambda$; that is $$\frac{-\lambda}{e^{-2\lambda}-1}<\frac{1}{2}.$$ Therefore $M(\lambda)>0$ for sufficiently small $t$. 

If $x=\lambda/(4t)$, 
$$ 
M\left(\frac{\lambda}{4t}\right) = \frac{2t(t-\lambda)}{4t^2-\lambda} -t -\frac{t-\lambda}{e^{-\lambda/(2t)}-1}. 
$$
When $t$ is sufficiently small,
$$  
\frac{2t(t-\lambda)}{4t^2-\lambda}-t = t\left( \frac{-4t^2+2t-\lambda} {4t^2-\lambda} \right).
$$
and when $\lambda<0$,
$$ 
\frac{t-\lambda}{e^{-\lambda/(2t)}-1} =O \left(e^{\lambda/(2t)}\right) =o(t). 
$$
Therefore, when $t$ is sufficiently small, 
$$ 
M\left(\frac{\lambda}{4t}\right) = \frac{2t(t-\lambda)}{4t^2-\lambda} -t -\frac{t-\lambda}{e^{-\lambda/(2t)}-1}=t+o(t)>0. 
$$ 
Therefore, (\ref{decreasing}) is true. 

Let $a_n=f^{2n}_{\lambda,t}(\lambda)$. 
From (\ref{decreasing}), the sequence $\{a_n\}$ is strictly decreasing as long as its terms remain in $[\lambda/(4t),\lambda]$. 
If $a_n\geq \lambda/(4t)$ for all $n\geq 1$, then there exists an $$a_*\in [\frac{\lambda}{4\lambda},\lambda]$$ such that $$\lim_{n\to \infty} a_n=a_*. $$  Then by the definition of $a_n$,  $$f^2_{\lambda,t}(a_*)=a_*,$$  which contradicts inequality (\ref{decreasing}). Therefore, the orbit of $\lambda$ eventually lands in $H$.  This completes the proof.

\end{proof}

\end{document}